\documentclass[11pt,reqno]{article}
\usepackage{amsmath,amssymb,amsthm,mathtools}
\usepackage{needspace,microtype}
\usepackage[a4paper,text={153mm,235mm},centering]{geometry}
\usepackage[mathscr]{eucal}
\usepackage{mathrsfs,authblk}
\allowdisplaybreaks
\usepackage[hidelinks]{hyperref}
\hypersetup{pdftitle={Fourier transform of color Batalin--Vilkovisky algebras}}
\newtheorem{ack}{Acknowledgements}
\newtheorem{introtheorem}{Theorem}

\newtheorem{introcorollary}[introtheorem]{Corollary}
\newtheorem{proposition}{Proposition}[section]
\newtheorem{corollary}[proposition]{Corollary}

\theoremstyle{definition}
\newtheorem{remark}{Remark}[section]
\theoremstyle{definition}
\newtheorem{definition}[proposition]{Definition}

\newcommand{\eps}{\varepsilon}
\newcommand{\heps}{\widehat\varepsilon}
\newcommand{\Sym}{\operatorname{Sym}}
\newcommand{\T}{\mathcal T}

\title{Fourier transform of color Batalin-Vilkovisky algebras}
\author[1]{Ruobing Chen\thanks{astrocola@163.com}}
\author[1]{Zhuyang Li\thanks{lzyscdx2020@163.com}}
\date{}
\affil[1]{School of Mathematics, Sichuan University, 
Chengdu 610064, P.R. China}
\begin{document}
\maketitle

\begin{abstract}
Let $X$ be a finite-dimensional $\mathbb Z\times G$-graded vector space over a field of characteristic zero, where $G$ is an abelian group with a commutation factor.
We prove that the Fourier transform identifies the polynomial polyvector algebras on $X$ and its shifted dual $X^\vee[1]$ as color Batalin-Vilkovisky algebras.
The Fourier transform also identifies the quantum BV complexes
associated with corresponding solutions of the quantum master equation.
This isomorphism preserves the $u$-adic filtrations
and hence induces an isomorphism of the associated spectral sequences.
\end{abstract}

\setcounter{tocdepth}{3}

\section{Introduction}
Let $X$ be a finite-dimensional vector space over a field $k$ of characteristic zero, and let $X^\vee$ be its dual.
The symmetric algebra $\Sym(X^\vee)$ and the exterior algebra $\Lambda(X)$ form a common example of Koszul duality \cite{BGS}.
Exchanging coordinate functions and constant vector fields gives a Fourier isomorphism between the Schouten Lie algebras of $X$ and $X^\vee [1]$.
Shoikhet uses this isomorphism to study Koszul duality under deformation quantization \cite{Shoikhet}.
Cattaneo and Felder prove a Gerstenhaber algebra isomorphism for shifted dual bundles \cite{CF}.

The Schouten bracket on the algebra of polynomial polyvector fields on $X$ $\T_X=\Sym(X^\vee\oplus X[-1])$ is generated by a Batalin-Vilkovisky (BV) operator \cite{Koszul}.
Cattaneo, Fiorenza and Longoni observe that a related Fourier transform respects the BV structure in graded geometry \cite{CFL}.
When the BV operator annihilates a Poisson bivector, it descends to Poisson cohomology.
For a unimodular quadratic Poisson structure on $\mathbb R^n$, Chen, Chen, Eshmatov and Yang identify the Poisson cohomologies of $\Sym (\mathbb R^n)^\vee$ and $\Lambda(\mathbb R^n)$ as BV algebras \cite{CCEY}.

We prove that the Fourier transform still intertwines the BV operators, when the graded symmetric algebras are defined using a commutation factor.

\begin{introtheorem}\label{thm:intro-fourier}
    Let $k$ be a field of characteristic zero, $G$ be an abelian group with commutation factor $\eps:G\times G\to k^\times$ and $X$ be a finite-dimensional $\mathbb Z\times G$-graded vector space.
    Put $X^!=X^\vee[1]$ and $\heps((m,g),(n,h))=(-1)^{mn}\eps (g,h)$ and write 
    $$
    \T_X=\Sym_{\heps}(X^\vee\oplus X[-1]),\quad \T_{X^!}=\Sym_{\heps}((X^!)^\vee\oplus X^![-1]).
    $$
    Then the Fourier transform $\mathcal{F}_X:\T_X\to\T_{X^!}$ is an isomorphism of $\mathbb Z\times G$-graded color BV algebras.
\end{introtheorem}

The coordinate algebras of $X$ and $X^!$ are $A=\Sym_{\heps}(X^\vee)$ and $A^!=\Sym_{\heps}(X[-1])$, respectively.
With the grading by generator length, $A$ and $A^!$ are Koszul dual to each other.
For a Poisson bivector $\pi_0$ on $X$, write $\mathrm{HP}^\bullet(A,\pi_0)$ for the cohomology of $(\T_X,d_{\pi_0})$, where $d_{\pi_0}=\{\pi_0,-\}$.
A quadratic bivector has polynomial degree $2$ and polyvector degree $2$.

\begin{introcorollary}\label{cor:intro-poisson-bv}
    Let $\pi_0\in \T_X$ be a quadratic Poisson bivector of bidegree $(2,0)$ with $\Delta_X\pi_0=0$.
    Then $\mathcal{F}_X\pi_0$ defines a quadratic Poisson structure on $A^!$ and $\mathcal{F}_X$ induces an isomorphism of color BV algebras
    $$
    \mathrm{HP}^\bullet(A,\pi_0)\cong \mathrm{HP}^\bullet(A^!,\mathcal{F}_X\pi_0).
    $$
\end{introcorollary}

The BV operators also come with the quantum master equation.
In cyclic formality, the BV operator on polyvector fields is the divergence operator.
In the definition of a formal unimodular Poisson structure, each coefficient of $\hbar$ is the sum of a bivector field and $u$ times a function \cite{WC}.
In BV quantization, a solution of the quantum master equation determines a differential used to describe quantum observables \cite{Schwarz, CMS}.

Following \cite{MW}, we consider solutions $\pi(u)=\pi_0+u\pi_1+\cdots\in\T_X[[u]]$ of bidegree $(2,0)$ of quantum master equation
\[
u\Delta_X\pi(u)+\tfrac12\{\pi(u),\pi(u)\}=0.
\]
We show that $\Delta_X+\{\pi_1,-\}$ induces a BV operator on Poisson cohomology and determines the first differential of the $u$-adic spectral sequence of the quantum BV complex.
The Fourier transform identifies the resulting BV algebras and induces an isomorphism of filtered quantum BV complexes, hence also of their $u$-adic spectral sequences.

With the constant term $\pi_0$ fixed, how much information of a solution of the quantum master equation is retained?
We address this question for a quadratic Poisson structure on a quantum exterior algebra associated with the Fermat cubic.
We show that the first differential of the $u$-adic spectral sequence determines each lift of $\pi_0$ modulo $ku$.
We further classify the associated filtered quantum BV complexes and the induced BV algebras on Poisson cohomology up to isomorphism.
In particular, we exhibit an infinite family of solutions whose quantum BV complexes are pairwise isomorphic as filtered complexes, while the induced color BV algebras are pairwise nonisomorphic.

The paper is organized as follows.
Section~\ref{sec:schouten} introduces the grading conventions and studies the Schouten bracket and the BV operator on the algebra of polynomial polyvector fields.
Section~\ref{sec:fourier} establishes the Fourier isomorphism of color BV algebras and the induced isomorphism on Poisson cohomology.
Section~\ref{sec:qme} shows that the Fourier transform identifies the quantum BV complexes associated with corresponding solutions of the quantum master equation and their $u$-adic spectral sequences.
Section~\ref{sec:examples} classifies the filtered quantum BV complexes and the induced color BV algebras arising from lifts of the quadratic Poisson bivector associated with the Fermat cubic.

\section{Schouten Lie algebras and the BV operator}\label{sec:schouten}

In this section we construct a color BV operator and the Schouten bracket on the
algebra of polyvector fields of a finite-dimensional bigraded vector space.

Let $k$ be a field of characteristic zero and $G$ an abelian group. A
\textit{commutation factor} on $G$ is a map $\eps:G\times G\to k^\times$ satisfying, for  $g,h,\ell\in G$,
$$
 \eps(g+h,\ell)=\eps(g,\ell)\eps(h,\ell),\ 
 \eps(g,h+\ell)=\eps(g,h)\eps(g,\ell) \  \text{and} \ 
 \eps(g,h)\eps(h,g)=1.
$$
Fix such a factor $\eps$. The following is a  commutation factor on $\widehat G=\mathbb Z\times G$ 
$$
 \heps((m,g),(n,h))=(-1)^{mn}\eps(g,h).
$$

Let $X$ be a finite-dimensional $\widehat G$-graded vector space over $k$.
For a homogeneous element $F$, write $\deg F=(|F|,g_F)$. We call
$|F|\in\mathbb Z$ its cohomological degree and $g_F\in G$ its internal
degree (or \textit{color}). For a $\widehat G$-graded vector space $V$, let
$\Sym_{\heps}(V)$ be the quotient of the tensor algebra
$\bigoplus_{r\geq0}V^{\otimes_k r}$ by the relations
$$
 v\otimes w=\heps(\deg v,\deg w)\,w\otimes v
 \quad \text{for any homogeneous } v,w\in V.
$$
Our conventions for shifts and graded duals are
$$
 X[r]^{n,g}=X^{n+r,g},\quad
 (X^\vee)^{n,g}=\operatorname{Hom}_k(X^{-n,-g},k).
$$
We denote suspension and desuspension by $s:X\to X[1]$ and
$s^{-1}:X\to X[-1]$, respectively.

The algebra of polynomial polyvector fields on $X$ is
$$
 \T_X=\Sym_{\heps}(X^\vee\oplus X[-1]).
$$
Put $A=\Sym_{\heps}(X^\vee)\subseteq\T_X$. A \textit{homogeneous $\heps$-derivation}
of $A$ is defined to be a homogeneous $k$-linear map $D:A\to A$ satisfying
$$
 D(ab)=D(a)b+\heps(\deg D,\deg a)aD(b)
$$
for homogeneous $a,b\in A$. Every homogeneous linear map $X^\vee\to A$ extends
uniquely to such a derivation. Restriction to $X^\vee$ therefore identifies
$\operatorname{Der}_{\heps}(A)$ with $A\otimes_k X$, and hence
$$
 \T_X\cong\operatorname{Sym}_{A,\heps}
 \bigl(\operatorname{Der}_{\heps}(A)[-1]\bigr).
$$

Choose a homogeneous basis $\{e_i\}_{i=1}^d$ of $X$ with dual basis $\{e_i^\vee\}_{i=1}^d$.
The algebra $\T_X$ has coordinate functions $x_i$ and shifted constant vector fields $\theta_i$, given by
\begin{align}
 \label{eq:coordinates}
 x_i=e_i^\vee\in X^\vee,\ 
 \deg x_i=(-|e_i|,-g_{e_i}),\ 
 \theta_i=s^{-1}e_i\in X[-1],\ 
 \deg\theta_i=(|e_i|+1,g_{e_i}).
\end{align}
For a monomial in $\T_X$, its polynomial degree counts the $x_i$-factors and its polyvector degree counts the $\theta_i$-factors.

For each generator $z$ among the $x_i$ and $\theta_i$, let $\partial_z$ be the left $\widehat\varepsilon$-derivation of $\mathcal T_X$ of degree $-\deg z$ determined by $\partial_z(w)=\delta_{zw}$ on these generators.
Thus, for homogeneous $F,G\in\T_X$,
\begin{equation}\label{eq:derivative}
 \partial_{z}(FG)=(\partial_{z}F)G+
 \heps(-\deg z,\deg F)F\partial_{z}G.
\end{equation}

For homogeneous linear operators $P,Q$ on a $\widehat G$-graded space, their
\textit{color commutator} is $[P,Q]_{\heps}=PQ-\heps(\deg P,\deg Q)QP$.

\begin{definition}[Color BV algebra]\label{def:color-bv}
A \textit{color BV algebra} is a pair $(C,\Delta)$, where $C$ is
a unital $\heps$-commutative $\widehat G$-graded algebra and $\Delta:C\to C$
is a $k$-linear map of bidegree $(-1,0)$ such that
$$
 \Delta^2=0,\quad \Delta(1)=0,\quad
 [[[\Delta,L_a]_{\heps},L_b]_{\heps},L_c]_{\heps}=0
$$
for any homogeneous $a,b,c\in C$. Here $L_a$ denotes left multiplication by $a$.
\end{definition}

We now define the operator $\Delta_X:\T_X\to\T_X$ and its
associated Schouten bracket $\{-,-\}:\T_X\otimes_ k\T_X\to\T_X$.
For homogeneous $F,G\in\T_X$, set
\begin{equation}
 \label{eq:bv-bracket}
 \Delta_X=\sum_{i=1}^d\partial_{x_i}\circ\partial_{\theta_i},\quad
 \{F,G\}=(-1)^{|F|}
 \bigl(\Delta_X(FG)-(\Delta_XF)G-(-1)^{|F|}F\Delta_XG\bigr).
\end{equation}
In the ordinary $\mathbb Z$-graded case, $\Delta_X$ has the coordinate
expression used by Merkulov and Willwacher \cite{MW}.

\begin{proposition}\label{prop:schouten}
Let $X$ be a finite-dimensional $\widehat G$-graded space. The operator
$\Delta_X=\sum_{i=1}^d\partial_{x_i}\circ\partial_{\theta_i}$ is independent of the choice of
homogeneous basis and makes $\T_X$ a color BV algebra.
Its associated Schouten bracket $\{-,-\}$ has degree $(-1,0)$ and, for any homogeneous
$F,G,H\in\T_X$, satisfies
\begin{align}
 \{F,G\}
 &=-(-1)^{(|F|-1)(|G|-1)}\eps(g_F,g_G)\{G,F\},\label{eq:skew}\\
 \{F,GH\}
 &=\{F,G\}H+
 (-1)^{(|F|-1)|G|}\eps(g_F,g_G)G\{F,H\},\label{eq:leibniz}\\
 \{F,\{G,H\}\}
 &=\{\{F,G\},H\}+
 (-1)^{(|F|-1)(|G|-1)}\eps(g_F,g_G)\{G,\{F,H\}\}.
 \label{eq:jacobi}
\end{align}
Moreover,
\begin{equation}\label{eq:delta-bracket}
 \Delta_X\{F,G\}=
 \{\Delta_XF,G\}+(-1)^{|F|-1}\{F,\Delta_XG\}.
\end{equation}
In particular, the shifted $\widehat G$-graded space $\T_X[1]$ carries a $\heps$-Lie algebra structure with bracket given by $[sF,sG]=s\{F,G\}$.
\end{proposition}

\begin{proof}

For any generators $z,w\in \{x_1,\cdots,x_d,\theta_1,\cdots,\theta_d\}$, the color commutator of derivations $\partial_z$ and
$\partial_w$ is also a derivation.
$[\partial_z,\partial_w]_{\widehat\varepsilon}$ vanishes on 
every generator of $\T_X$, then it vanishes on all of $\T_X$, and
\begin{equation}\label{eq:derivative-commutation}
 \partial_z\partial_w=\heps(\deg z,\deg w)\partial_w\partial_z.
\end{equation}

To check that $\Delta_X$ is independent of the choice of homogeneous basis, let $e'_a=\sum_iM_{ia}e_i$ be another homogeneous basis.
The corresponding coordinate derivatives are related by
$$
 \partial_{x'_a}=\sum_iM_{ia}\partial_{x_i},\quad
 \partial_{\theta'_a}=\sum_j(M^{-1})_{aj}\partial_{\theta_j}.
$$
Thus,
$$
 \sum_a\partial_{x'_a}\partial_{\theta'_a}
 =\sum_{i,j}(MM^{-1})_{ij}\partial_{x_i}\partial_{\theta_j}
 =\Delta_X.
$$

We verify the color BV axioms.
The degree of each term $\partial_{x_i}\partial_{\theta_i}$ is $(-1,0)$, and so dose for $\Delta_X$.
By \eqref{eq:derivative-commutation},  the terms anticommute.
Therefore, $\Delta_X^2=0$.
Each term is a composition of two derivations, so $\Delta_X$ has order at most two.
Finally, $\Delta_X(1)=0$.

Next we check the skew-symmetry and Leibniz identities for the bracket.
Expanding $\Delta_X(FG)$ using the product rule \eqref{eq:derivative}, we obtain
\begin{align}\label{proofid}
 \{F,G\}=\sum_i\bigl(&
 \heps(-\deg e_i,\deg F)(\partial_{x_i}F)(\partial_{\theta_i}G)\\ \nonumber
 &+(-1)^{|F|}\eps(g_{e_i},g_{e_i})
 \heps(\deg e_i,\deg F)(\partial_{\theta_i}F)(\partial_{x_i}G)\bigr).
\end{align}
Interchanging $F$ and $G$ in \eqref{proofid} gives the color skew-symmetry \eqref{eq:skew}.
The product rule gives the color Leibniz identity \eqref{eq:leibniz}.

To verify the Jacobi identity, we evaluate the bracket on the generators:
\begin{align*}
 \{\theta_i,x_j\}=(-1)^{|e_i|+1}\delta_{ij},\
 \{x_i,\theta_j\}=(-1)^{|e_i|}\eps(g_{e_i},g_{e_i})\delta_{ij},\
 \{x_i,x_j\}=0,\  \{\theta_i,\theta_j\}=0.
\end{align*}
By \eqref{eq:skew} and \eqref{eq:leibniz}, the difference between the two sides of \eqref{eq:jacobi} is a derivation in each argument.
Thus, it is enough to check \eqref{eq:jacobi} on triples of generators.
Since the bracket of any two generators is a scalar, each term in \eqref{eq:jacobi} vanishes on any triples of generators.

Finally, we check \eqref{eq:delta-bracket} and color Lie identities.
Applying $\Delta_X$ to the formula \eqref{eq:bv-bracket} and using $\Delta_X^2=0$ yields \eqref{eq:delta-bracket}.
Since suspension lowers the cohomological degree by one and preserves the internal degree, \eqref{eq:skew} and \eqref{eq:jacobi} give the color skew-symmetry and Jacobi identities for the bracket $[sF,sG]=s\{F,G\}$.
\end{proof}

\section{The Fourier Transform}\label{sec:fourier}

In this section, we construct a Fourier transform between the color BV algebras of
polynomial polyvector fields on $X$ and $X^\vee[1]$. This isomorphism
underlies the applications to Poisson cohomology and the quantum master
equation.

\subsection{The Fourier transform and Poisson cohomology}

Put $X^!=X^\vee[1]$. The algebra of polynomial functions on $X^!$ is
$$
A^!=\operatorname{Sym}_{\widehat\varepsilon}((X^!)^\vee)
\cong\operatorname{Sym}_{\widehat\varepsilon}(X[-1]).
$$
With the grading by generator length, $A=\operatorname{Sym}_{\widehat\varepsilon}(X^\vee)$ and $A^!$ are Koszul algebras and are Koszul dual to one another in the sense of \cite{LV}.
Throughout this paper, we use the convention of \cite{LV}. 
The Koszul dual algebra is the weightwise graded dual of the Koszul dual coalgebra, retaining the suspension.
Let $(e_i)_{i=1}^d$ be the homogeneous basis of $X$ chosen in
Section~\ref{sec:schouten}, with dual basis $(e_i^\vee)_{i=1}^d$.
Recall that $x_i=e_i^\vee$ and $\theta_i=s^{-1}e_i$ are the
generators of $\T_X$ in \eqref{eq:coordinates}.
With respect to the basis $f_i=se_i^\vee$ of $X^!$, the algebra
$\T_{X^!}=\Sym_{\heps}((X^!)^\vee\oplus X^![-1])$
has generators
$$
 y_i=f_i^\vee,\quad \deg y_i=(|e_i|+1,g_{e_i}),\quad
 \xi_i=s^{-1}f_i,\quad \deg\xi_i=(-|e_i|,-g_{e_i}).
$$
On $X^!$, $y_i$ are the coordinate functions and the $\xi_i$ represent
the shifted constant vector fields.
The BV operators on $\T_X$ and $\T_{X^!}$ are
$ \Delta_X=\sum_i\partial_{x_i}\partial_{\theta_i}$ and
$ \Delta_{X^!}=\sum_i\partial_{y_i}\partial_{\xi_i}$, respectively.

\begin{proposition}\label{prop:fourier}
The map $\mathcal{F}_X:\mathcal{T}_X\to\mathcal{T}_{X^!}$ defined on generators by
\begin{equation}\label{eq:fourier}
 \mathcal{F}_X(x_i)=\xi_i,\quad
 \mathcal{F}_X(\theta_i)=\varepsilon(g_{e_i},g_{e_i})y_i
\end{equation}
is an isomorphism of $\widehat G$-graded color BV algebras.
\end{proposition}

\begin{proof}
First, we show that $\mathcal{F}_X$ is an isomorphism of graded algebras.
The assignments in \eqref{eq:fourier} preserve degrees, then extend to $\mathcal{T}_X$ a $\widehat G$-graded algebra homomorphism $\mathcal{F}_X$.
Since $\varepsilon(g_{e_i},g_{e_i})^2=1$, the inverse of $\mathcal{F}_X$ sends $\xi_i$ to $x_i$ and $y_i$ to $\varepsilon(g_{e_i},g_{e_i})\theta_i$.
Under a homogeneous change of basis, $x_i$ and $\xi_i$ transform in the same way, as do $\theta_i$ and $y_i$.
Since $\varepsilon(g_{e_i},g_{e_i})$ is constant on each homogeneous component, $\mathcal{F}_X$ is independent of the choices of basis.

It remains to show that $\mathcal{F}_X$ preserves the BV operators.
For any $F\in\T_X$, we have
$$
 \mathcal{F}_X\bigl(\partial_{x_i}(\partial_{\theta_i}F)\bigr)
 =\eps(g_{e_i},g_{e_i})
   \partial_{\xi_i}\bigl(\partial_{y_i}(\mathcal{F}_XF)\bigr)
 =\partial_{y_i}\bigl(\partial_{\xi_i}(\mathcal{F}_XF)\bigr).
$$
Summing over $i$,
\[
 \mathcal{F}_X\circ\Delta_X
 =\Delta_{X^!}\circ\mathcal{F}_X.
\]
Since $\mathcal{F}_X$ preserves multiplication and
degrees, it also preserves the bracket, 
\begin{align}\label{eq:fourier-bv}
 \mathcal{F}_X\Delta_X=\Delta_{X^!}\mathcal{F}_X,
 \quad
 \mathcal{F}_X\{F,G\}=\{\mathcal{F}_XF,\mathcal{F}_XG\}.
\end{align}
\end{proof}

Let $\pi_0\in\mathcal{T}_X$ with bidegree $(2,0)$ satisfying $\{\pi_0,\pi_0\}=0$ and $\Delta_X\pi_0=0$.
Now we identify the BV structures on the cohomologies associated with $\pi_0$ and its Fourier transform.
Then
$d_{\pi_0}=\{\pi_0,-\}$ is a derivation of $\T_X$ of bidegree $(1,0)$.
The Jacobi identity gives $d_{\pi_0}^2=0$, while \eqref{eq:delta-bracket} and $\Delta_X\pi_0=0$ give $d_{\pi_0}\Delta_X+\Delta_Xd_{\pi_0}=0$. Hence $\Delta_X$ induces a BV operator on $\mathrm H(\mathcal T_X,d_{\pi_0})$.

Write $\pi_0^!=\mathcal{F}_X\pi_0$ and $d_{\pi_0^!}=\{\pi_0^!,-\}$.
Since $\mathcal{F}_X$ preserves the bracket and the BV operator, it gives
an isomorphism of differential graded color BV algebras
$$
 (\T_X,d_{\pi_0},\Delta_X)
 \xrightarrow{\ \mathcal{F}_X\ }
 (\T_{X^!},d_{\pi_0^!},\Delta_{X^!}).
$$
By \eqref{eq:fourier}, the Fourier transform exchanges polynomial degree
and polyvector degree, so it takes quadratic bivectors to quadratic bivectors.
The following corollary is a color version of \cite[Theorem~1.3]{CCEY}.

\begin{corollary}\label{cor:poisson-bv}
Let $\pi_0\in\T_X$ be a quadratic Poisson bivector of bidegree $(2,0)$ satisfying $\Delta_X\pi_0=0$.
Then $\pi_0^!$ is also a quadratic Poisson bivector on $X^!$ satisfying $\Delta_{X^!}\pi_0^!=0$.
The Fourier transform induces an isomorphism of color BV algebras
$$
 \mathrm{H}(\mathcal{F}_X):\bigl(\mathrm{HP}^\bullet(A,\pi_0),\mathrm{H}(\Delta_X)\bigr)
 \longrightarrow
 \bigl(\mathrm{HP}^\bullet(A^!,\pi_0^!),\mathrm{H}(\Delta_{X^!})\bigr),
$$
where
 $\mathrm{HP}^\bullet(A,\pi_0)=\mathrm{H}^\bullet(\T_X,\{\pi_0,-\})$ and
 $\mathrm{HP}^\bullet(A^!,\pi_0^!)=\mathrm{H}^\bullet(\T_{X^!},\{\pi_0^!,-\})$ are the respective Poisson cohomologies.
\end{corollary}

\subsection{The BV operators for the polynomial and exterior algebras}

We compare $\Delta_X$ and $\Delta_{X^!}$ with the BV operators obtained by Poincaré duality in \cite{CCEY}. Suppose that $G$ is trivial and that $X$ is $n$-dimensional and concentrated in cohomological degree zero. Then
$
A=\operatorname{Sym}(X^\vee)=k[x_1,\ldots,x_n],$ and $
A^!=\Lambda(X)=\Lambda(y_1,\ldots,y_n),
$
with $x_i$ of degree zero and $y_i$ of degree one. Their de Rham algebras are respectively identified with the algebras of polynomial differential forms
$$
\Omega_A=A\otimes\Lambda(dx_1,\ldots,dx_n),\quad
\Omega_{A^!}=A^!\otimes k[dy_1,\ldots,dy_n].
$$

We equip the algebra of polynomial differential forms with the total grading determined by
$$
|x_i|=0,\quad |dx_i|=-1,
\quad
|y_i|=1,\quad |dy_i|=0.
$$
With respect to total grading, the de Rham differentials have degree $-1$ and are given by
$$
d_A=\sum_i dx_i\partial_{x_i},
\quad
d_{A^!}=\sum_i dy_i\partial_{y_i}.
$$
Write
$$
\Omega_{A^!}=\bigoplus_{q\geq 0}\Omega_{A^!}^{(q)},
\quad
\Omega_{A^!}^{(q)}
=\{\omega\in\Omega_{A^!}: \text{the polynomial degree of } \omega \text{ in the } dy \text{ is } q\}.
$$
Taking the dual with respect to the polynomial degrees in $dy$ degree, 
$$
\Omega_{A^!}^{\vee}
=
\bigoplus_{q\geq 0}
\operatorname{Hom}_{ k}(\Omega_{A^!}^{(q)}, k)
\cong
\Lambda(z_1,\ldots,z_n)\otimes k[\xi_1,\ldots,\xi_n].
$$
Here $z_i$ is dual to $y_i$ and $x_i$ denotes the dual direction to $dy_i$.
We use the pairing
\[
 \bigl\langle z_I\xi^\alpha,\,y_J(dy)^\beta\bigr\rangle
 =\delta_{IJ}\delta_{\alpha\beta}\prod_{i=1}^n\alpha_i!,
 \quad
 I,J\subseteq\{1,\ldots,n\},\quad
 \alpha,\beta\in\mathbb N^n,
\]
where exterior products are written in increasing index order.
With respect to this pairing, the dual of $\partial_{y_i}$ is multiplication by $z_i$ and the dual of multiplication by $dy_i$ is $\partial_{\xi_i}$.
Hence, $d_{A^!}^{\vee}=\sum_i z_i\partial_{\xi_i}.$

Write $I^c$ for the complement of $I$.
For any $f\in A$ and $F\in k[\xi_1,\ldots,\xi_n]$, set
\begin{align*}
 \operatorname{PD}_A:\mathcal{T}_X
 &\longrightarrow \Omega_A,
 &
 \operatorname{PD}_{A^!}:\mathcal{T}_{X^!}
 &\longrightarrow \Omega_{A^!}^{\vee},\\
 f\theta_I
 &\longmapsto (-1)^{\sum_{i\in I}(i-1)}f\,dx_{I^c},
 &
 y_I F(\xi)
 &\longmapsto (-1)^{\sum_{i\in I}(i-1)}z_{I^c}F(\xi).
\end{align*}
Both maps are isomorphisms of degree $-n$.
Under these two isomorphisms, $d_A$ and $d_{A^!}^{\vee}$ give the two BV operators:
$$
\operatorname{PD}_A^{-1}d_A\operatorname{PD}_A=\Delta_X,\quad
\operatorname{PD}_{A^!}^{-1}d_{A^!}^{\vee}\operatorname{PD}_{A^!}
=\Delta_{X^!}.
$$

For $I=\{i_1<\cdots<i_r\}$, the map $\operatorname{PD}_A$ is the contraction with the volume form $dx_1\cdots dx_n$
$$
 \operatorname{PD}_A(f\theta_I)=
 \iota_{\partial_{x_{i_1}}}\cdots
 \iota_{\partial_{x_{i_r}}}
 (f\,dx_1\cdots dx_n).
$$
Let $\lambda:A^!\to k$ be the map that takes the coefficient of $y_1\cdots y_n$.
For $a\in\Lambda^r(X)$ and $b\in A^!$, the map $\operatorname{PD}_{A^!}$ satisfies
$ \operatorname{PD}_{A^!}(a)(b)=(-1)^{r(r-1)/2}\lambda(ab).$

For $i=i_s\in I$, the sign arising in either conjugation formula is
$ (-1)^{i-s}(-1)^{i-1}=(-1)^{s-1}$,
which agrees with the sign obtained by differentiating the $s$-th factor of $\theta_I$ or $y_I$.
For the corresponding duality between Poisson homology and cohomology on an orientable unimodular Poisson manifold, see \cite{Xu}.

\subsection{Cocycle twisting}\label{sec:comparison}\label{rem:cocycle-bv}

We recall the cocycle twist of a $\widehat G$-graded algebra; see \cite{BM}.
Let $G$ be an abelian group.
A \textit{normalized $2$-cocycle} on $\widehat G$ is a map $\sigma:\widehat G\times\widehat G\to k^\times$ satisfying
$$
 \sigma(\alpha,\beta)\sigma(\alpha+\beta,\gamma)
 =\sigma(\beta,\gamma)\sigma(\alpha,\beta+\gamma),
 \quad
 \sigma(0,\alpha)=\sigma(\alpha,0)=1
$$
for all $\alpha,\beta,\gamma\in\widehat G$.

Let $B=\bigoplus_{g\in G}B_g$ be a unital associative $G$-graded algebra.
Its cocycle twist has the same underlying graded vector space with multiplication
$$
 a\star b=\sigma(g,h)ab,
 \quad
 a\in B_g,\quad b\in B_h.
$$
The cocycle identity makes this twist product associative, and normalization preserves the unit.
If $B$ is $\varepsilon$-commutative for a commutation factor $\varepsilon$ on $G$, then the twisted product is $\varepsilon^\tau$-commutative, where
$$
 \varepsilon^\sigma(g,h)
 =\varepsilon(g,h)\frac{\sigma(g,h)}{\sigma(h,g)}.
$$

We apply this construction to $\mathcal{T}_X$ and $\mathcal{T}_{X^!}$, taking $\widehat G=\mathbb Z\times G$ as the group.
The commutation factor $\varepsilon$ on $G$ determines a homomorphism $p_\varepsilon:G\to\mathbb Z/2$ by $\varepsilon(g,g)=(-1)^{p_\varepsilon(g)}$.
By Bahturin and Montgomery~\cite[Theorem~2.3]{BM}, there is a \textit{normalized $2$-cocycle} $\sigma_0$ on $G$ such that
$$
 \varepsilon(g,h)\frac{\sigma_0(g,h)}{\sigma_0(h,g)}
 =(-1)^{p_\varepsilon(g)p_\varepsilon(h)}.
$$

A normalized $2$-cocycle on $\widehat G$ is
$
 \sigma((m,g),(n,h))
 =\sigma_0(g,h)(-1)^{n p_\varepsilon(g)},
$
and the corresponding commutation factor is
$
 \widehat{\varepsilon}^{\sigma}((m,g),(n,h))
 =(-1)^{(m+p_\varepsilon(g))(n+p_\varepsilon(h))}.
$
Thus the twisted algebras are supercommutative with parity $m+p_\varepsilon(g)$ in degree $(m,g)$.

To express the BV operators in terms of the twisted product, we introduce the corresponding coordinate derivatives.
For either twisted algebra, let $z$ and $w$ be its coordinate generators.
Write $\partial_z^\star$ for the left $\widehat{\varepsilon}^{\sigma}$-derivation that satisfies $\partial_z^\star(w)=\delta_{zw}$.
For any homogeneous $F$, we have
\begin{align}\label{eq:dervative-formula}
  \partial_z^\star(F)
 =\frac{\sigma(-\deg z,\deg F)}
 {\sigma(-\deg z,\deg z)}\,\partial_zF.   
\end{align}
Set
$
 c_i=\sigma_0(g_{e_i},-g_{e_i})
 (-1)^{|e_i|p_\varepsilon(g_{e_i})}\in k^\times.
$
Applying \eqref{eq:dervative-formula} to the coordinate, it gives
$$
 \Delta_X
 =\sum_i c_i\,\partial_{x_i}^\star\partial_{\theta_i}^\star,
 \quad
 \Delta_{X^!}
 =\sum_i\varepsilon(g_{e_i},g_{e_i})c_i\,
 \partial_{y_i}^\star\partial_{\xi_i}^\star.
$$
After changing the coordinates,
$
 \theta_i'=c_i^{-1}\theta_i
$ and $
 y_i'=\bigl(\varepsilon(g_{e_i},g_{e_i})c_i\bigr)^{-1}y_i,
$
the two operators take the form
$$
 \Delta_X
 =\sum_i\partial_{x_i}^\star\partial_{\theta_i'}^\star,
 \quad
 \Delta_{X^!}
 =\sum_i\partial_{y_i'}^\star\partial_{\xi_i}^\star.
$$

\section{The quantum master equation}\label{sec:qme}

In this section we show that the Fourier transform carries solutions of the quantum master equation on $X$ to solutions on $X^!$ and intertwines the associated differentials.
It induces isomorphisms between the corresponding BV algebras on Poisson cohomology and between the $u$-adic spectral sequences.

\subsection{The twisted differential}

Let $u$ be a formal variable of degree $(2,0)$.
The following conventions also work for $\T_{X^!}$.
Denote
$\T_X[u]$ as the polynomial algebra and $\T_X[[u]]$ as its
$u$-adic completion.
Thus the coefficients of a series in $\T_X[[u]]$ are polynomial polyvectors.
Its component of degree $(n,g)$ is
$$
 \bigl(\T_X[[u]]\bigr)^{n,g}=\prod_{r\geq0}u^r\T_X^{n-2r,g}.
$$
The product and bracket extend $ k[[u]]$-bilinearly to formal power series in $u$ via the Cauchy product.

The BV operators $\Delta_X,\Delta_{X^!}$ and the Fourier transform $\mathcal{F}_X$ together with its inverse extend coefficientwise to $\T_X[[u]]$ and $\T_{X^!}[[u]]$, respectively.
These extensions are continuous with respect to the $u$-adic topology.

Let $\pi(u)\in\T_X[[u]]$ have bidegree $(2,0)$, and
write
$$
 \pi(u)=\sum_{r\geq0}u^r\pi_r,
 \quad \deg\pi_r=(2-2r,0).
$$
The \textit{quantum master equation} for $\pi(u)$ is
\begin{align}\label{eq:quantum-master-equation}
     u\Delta_X\pi(u)+\frac12\{\pi(u),\pi(u)\}=0.
\end{align}
For any solution of quantum master equation, set the $k[[u]]$-linear operator
\begin{equation}
 \label{eq:twisted differential}
D_\pi:\mathcal T_X[[u]]\longrightarrow\mathcal T_X[[u]],\quad
D_\pi=u\Delta_X+\{\pi(u),-\}.
\end{equation}
It has bidegree $(1,0)$ and preserves the $u$-adic filtration. 
In particular, it is continuous.
If $\pi(u)=\pi_0$ is independent of $u$, then
$$
d_{\pi_0}=\{\pi_0,-\}\quad\text{on }\mathcal T_X,\quad
D_{\pi_0}=d_{\pi_0}+u\Delta_X\quad\text{on }\mathcal T_X[[u]],
$$
where $d_{\pi_0}$ acts coefficientwise on power series.
 Write $\pi^!(u)=\mathcal{F}_X\pi(u)$ for the Fourier transform of $\pi(u)$.
\begin{proposition}\label{prop:qme}
Let $\pi(u)\in\mathcal{T}_X[[u]]$ be a homogeneous element of bidegree $(2,0)$.
Then
\begin{align}
D_\pi^2
&=
\left\{
u\Delta_X\pi(u)
+\frac12\{\pi(u),\pi(u)\},
-
\right\},
\label{eq:curvature}
\\
\mathcal{F}_X D_\pi
&=
D_{\pi^!}\mathcal{F}_X.
\label{eq:twisted-fourier}
\end{align}
If $\pi(u)$ satisfies the quantum master equation, then so does $\pi^!(u)$.
The shifted Fourier transform is an isomorphism of complete differential graded $\widehat{\varepsilon}$-Lie algebras
\[
(\mathcal{T}_X[[u]][1],\,sD_\pi s^{-1})
\xrightarrow{\ s\mathcal{F}_X s^{-1}\ }
(\mathcal{T}_{X^!}[[u]][1],\,sD_{\pi^!}s^{-1}).
\]
\end{proposition}

\begin{proof}
First, we compute $D_\pi^2$.
For any $F\in\mathcal T_X[[u]]$, by definition \eqref{eq:twisted differential}, we have 
$$
\begin{aligned}
D_\pi^2F
&\overset{\eqref{eq:twisted differential}}{=}u\Delta_X\bigl(u\Delta_XF+\{\pi(u),F\}\bigr)
  +\bigl\{\pi(u),u\Delta_XF+\{\pi(u),F\}\bigr\}\\
&\overset{\Delta_X^2=0}{=}u\bigl(\Delta_X\{\pi(u),F\}+\{\pi(u),\Delta_XF\}\bigr)+\{\pi(u),\{\pi(u),F\}\}\\
&\overset{\eqref{eq:delta-bracket}}{=}
u\{\Delta_X\pi(u),F\}
+\{\pi(u),\{\pi(u),F\}\}\\
&=
u\{\Delta_X\pi(u),F\}
+\tfrac12\{\{\pi(u),\pi(u)\},F\}.
\end{aligned}
$$
This proves \eqref{eq:curvature}.

By \eqref{eq:fourier-bv}, $\mathcal{F}_X$ intertwines the BV operators and preserves the Schouten brackets.
This gives \eqref{eq:twisted-fourier} and carries the quantum master equation for $\pi(u)$ to the quantum master equation for $\pi^!(u)$.
For any solution $\pi(u)$ or $\pi^!(u)$ ,\eqref{eq:curvature} gives $D_\pi^2=D_{\pi^!}^2=0$.

Finally, \eqref{eq:delta-bracket} and the Jacobi identity show that $D_\pi$ and $D_{\pi^!}$ are derivations of respective Schouten brackets.
Since $\mathcal{F}_X$ and its inverse act coefficientwise, they preserve the $u$-adic filtrations.
Thus $s\mathcal{F}_Xs^{-1}$ is an isomorphism of complete differential graded $\widehat{\varepsilon}$-Lie algebras.
\end{proof}

For each solution $\pi(u)$ of \eqref{eq:quantum-master-equation}, we call the cochain complex $(\T_X[[u]],D_\pi)$ the \emph{quantum BV complex} associated with $\pi(u)$ (cf.~\cite{CM}).
By \eqref{eq:twisted-fourier}, the Fourier transform gives an isomorphism of filtered complexes
$$
\mathcal F_X\colon
(\mathcal T_X[[u]],D_\pi)
\xrightarrow{\ \sim\ }
(\mathcal T_{X^!}[[u]],D_{\pi^!})
$$
with respect to the $u$-adic filtrations.

\begin{corollary}\label{cor:quantum-bv-cohomology}
Let $\pi(u)\in\mathcal{T}_X[[u]]$ be a homogeneous solution of the quantum master equation of bidegree $(2,0)$.
The Fourier transform induces a degree-preserving $k[[u]]$-linear isomorphism
$$
\mathrm{H}(\mathcal{T}_X[[u]],D_\pi)
\xrightarrow{\ \mathrm{H}(\mathcal{F}_X)\ }
\mathrm{H}(\mathcal{T}_{X^!}[[u]],D_{\pi^!}).
$$
After shifting by one, this isomorphism preserves the induced Lie brackets.
If $\pi(u)$ is polynomial in $u$, it also induces a degree-preserving $k[u]$-linear isomorphism between the cohomologies of $(\mathcal T_X[u],D_\pi)$ and
$(\mathcal T_{X^!}[u],D_{\pi^!})$ that preserve degree.
\end{corollary}

\begin{proof}
By passing to cohomology, we have the first statement follows from Proposition~\ref{prop:qme}.
If $\pi(u)$ is polynomial in $u$, the
differentials, $\mathcal{F}_X$ and $\mathcal{F}_X^{-1}$ restrict to
$\mathcal T_X[u]$ and $\mathcal T_{X^!}[u]$ give the result over $ k[u]$.
\end{proof}

\begin{remark}
The operator $D_\pi$ is a derivation of the Schouten bracket, but it is NOT a derivation of the product measured by $u$ times the bracket.
More precisely, for homogeneous $F,G\in\mathcal{T}_X[[u]]$,
\[
D_\pi(FG)-(D_\pi F)G-(-1)^{|F|}F D_\pi G
=
(-1)^{|F|}u\{F,G\}.
\]
\end{remark}

\subsection{The induced BV operator and the \texorpdfstring{$u$}{u}-adic spectral sequence}

Let $\pi(u)$ be a solution of the quantum master equation of degree $(2,0)$.
The constant and linear coefficients of $D_\pi$ on $X$ are
$
d_{\pi_0}=\{\pi_0,-\}$ and
$\Delta_X^{\mathrm q}=\Delta_X+\{\pi_1,-\}
$
of degrees $(1,0)$ and $(-1,0)$, respectively.
On $X^!$, let $\pi_r^!=\mathcal{F}_X\pi_r$, then
$\Delta_{X^!}^{\mathrm q}=\Delta_{X^!}+\{\pi_1^!,-\}$.
\begin{proposition}\label{prop:cohomology}
Let $\pi(u)\in\mathcal T_X[[u]]$ be a solution of the quantum master equation of degree $(2,0)$.
The pair
$\bigl(\mathrm{H}(\T_X,d_{\pi_0}),\mathrm{H}(\Delta_X^{\mathrm q})\bigr)$
is a color BV algebra. The Fourier transform $\mathcal{F}_X$ induces an isomorphism of color BV algebras
\begin{equation}\label{eq:cohom-fourier}
 \bigl(\mathrm{H}(\T_X,d_{\pi_0}),\mathrm{H}(\Delta_X^{\mathrm q})\bigr)
 \xrightarrow[\ \cong\ ]{\ \mathrm{H}(\mathcal{F}_X)\ }
 \bigl(\mathrm{H}(\T_{X^!},d_{\pi_0^!}),
 \mathrm{H}(\Delta_{X^!}^{\mathrm q})\bigr).
\end{equation}
\end{proposition}

\begin{proof}
The constant term of the quantum master equation \eqref{eq:quantum-master-equation} gives $\{\pi_0,\pi_0\}=0$, so $d_{\pi_0}^2=0$ by \eqref{eq:jacobi}.
Since $\{\pi_1,\pi_0\}=\{\pi_0,\pi_1\}$ by \eqref{eq:skew},
the coefficient of $u$ gives
$$
\Delta_X^{\mathrm q}\pi_0
=\Delta_X\pi_0+\{\pi_1,\pi_0\}=0.
$$

By \eqref{eq:jacobi} and \eqref{eq:delta-bracket},
$\Delta_X^{\mathrm q}$ is a derivation of the Schouten bracket.
Hence, for every $a\in\T_X$,
$$
\Delta_X^{\mathrm q}d_{\pi_0}a
=\{\Delta_X^{\mathrm q}\pi_0,a\}
-\{\pi_0,\Delta_X^{\mathrm q}a\}
=-d_{\pi_0}\Delta_X^{\mathrm q}a.
$$
Thus $\Delta_X^{\mathrm q}$ induces an operator $\mathrm{H}(\Delta_X^{\mathrm q})$ on
$\mathrm H(\T_X,d_{\pi_0})$.

Let $a$ satisfy $d_{\pi_0}a=0$, we have
$$
(\Delta_X^{\mathrm q})^2a
\overset{\Delta_X^2=0}{=}\left\{\Delta_X\pi_1
+\frac12\{\pi_1,\pi_1\},a\right\}
\overset{\eqref{eq:quantum-master-equation}}{=}-\{d_{\pi_0}\pi_2,a\}
\overset{\{\pi_0,a\}=0}{=}-d_{\pi_0}\{\pi_2,a\}.
$$
Thus $\mathrm H(\Delta_X^{\mathrm q})^2=0$.

Since $d_{\pi_0}$ is a derivation of the product and the Schouten bracket, both of them descend to cohomology.
As $\{\pi_1,-\}$ is a derivation of the product, $\Delta_X^{\mathrm q}$ has order at most two, annihilates the unit and generates the same bracket as $\Delta_X$.
These properties pass to cohomology, so $\mathrm H(\Delta_X^{\mathrm q})$ is a color BV operator.

Finally, $\pi_r^!=\mathcal{F}_X\pi_r$ and \eqref{eq:fourier-bv} gives
$$
\mathcal{F}_X d_{\pi_0}
=d_{\pi_0^!}\mathcal{F}_X,\quad
\mathcal{F}_X\Delta_X^{\mathrm q}
=\Delta_{X^!}^{\mathrm q}\mathcal{F}_X.
$$
Therefore, $\mathcal{F}_X$ induces
an algebra isomorphism on cohomology and preserves the induced BV
operators. This proves \eqref{eq:cohom-fourier}.
\end{proof}

Equip $\mathcal{T}_X[[u]]$ with the $u$-adic filtration,
$$
F^p=u^p\mathcal{T}_X[[u]]\quad\text{for }p\geq 0,
\quad
F^p=\mathcal{T}_X[[u]]\quad\text{for }p<0.
$$
The expansion
$$
D_\pi=d_{\pi_0}+u\Delta_X^{\mathrm q}+O(u^2)
$$
shows that $D_\pi$ preserves this filtration.
The first page of the associated spectral sequence is determined by the cohomology of $d_{\pi_0}$, and its first differential is induced by $\Delta_X^{\mathrm q}$.
The Fourier transform preserves the filtration and identifies the corresponding spectral sequences on $X$ and $X^!$.

Write $\operatorname{gr}_F^p=F^p/F^{p+1}$.
In $E_r^{p,q}$, the index $p$ is the filtration degree and $p+q$ is the cohomological degree.
Since $|u|=2$, for any $p\geq 0$, each class of degree $p+q$ in $\operatorname{gr}_F^p$ is represented by $u^pa$ with $a\in\mathcal T_X^{q-p}$.
The differential on the $r$-th page has bidegree $(r,1-r)$:
$$
d_r:E_r^{p,q}\longrightarrow E_r^{p+r,q-r+1}.
$$

\begin{proposition}\label{prop:quantum-spectral-sequence}
Let $\pi(u)\in\mathcal{T}_X[[u]]$ be a solution of the quantum master equation of bidegree $(2,0)$.
For the $u$-adic filtration $\{E_r^{p,q}\}$, the first page and its differential are
\begin{equation}\label{eq:quantum-spectral-e1}
\begin{aligned}
E_1^{p,q}
\cong u^p\mathrm{H}^{q-p}(\mathcal{T}_X,d_{\pi_0}),\quad
d_1(u^p[a])
=u^{p+1}\mathrm{H}(\Delta_X^{\mathrm q})[a],
\end{aligned}
\qquad p\geq 0.
\end{equation}
The Fourier transform induces an isomorphism between the corresponding $u$-adic spectral sequences on every page.
\end{proposition}

\begin{proof}
For $p\geq 0$, we have $E_0^{p,q}
\cong u^p\mathcal{T}_X^{q-p}.$
The differential on $E_0^{p,q}$ is given by the constant term of $D_\pi$,
$
d_0(u^pa)=u^p d_{\pi_0}a.
$
Taking cohomology on $E_0^{p,q}$ gives $E_1^{p,q}
\cong u^p\mathrm{H}^{q-p}(\mathcal{T}_X,d_{\pi_0})$.

To compute $d_1$, let $a\in\mathcal{T}_X^{q-p}$ satisfy $d_{\pi_0}a=0$.
Then
\[
D_\pi(u^pa)
\equiv u^{p+1}\Delta_X^{\mathrm q}a
\pmod{F^{p+2}}.
\]
Passing to $E_1$ gives
\[
d_1(u^p[a])
=
u^{p+1}\mathrm{H}(\Delta_X^{\mathrm q})[a].
\]

Finally, $\mathcal F_X$ and its inverse preserve the $u$-adic filtrations.
Hence, by \eqref{eq:twisted-fourier}, $\mathcal F_X$ induces an isomorphism of spectral sequences, given on the $E_1$-page by $ u^p[a]\longmapsto u^p[\mathcal F_Xa]$.
By \eqref{eq:cohom-fourier} and \eqref{eq:quantum-spectral-e1}, this isomorphism intertwines the $d_1$-differentials on the two $E_1$-pages.
\end{proof}

By \eqref{eq:quantum-spectral-e1}, each row of the $E_1$-page, after suppressing the powers of $u$, is a complex with differential $\mathrm{H}(\Delta_X^{\mathrm q})$.
Since $E_1^{-1,q}=0$, we have $E_2^{0,q}=\ker(d_1\colon E_1^{0,q}\to E_1^{1,q})$.
Taking cohomology row by row, we obtain
\begin{equation}\label{eq:quantum-spectral-e2}
E_2^{p,q}\cong
\begin{cases}
\ker\bigl(
\mathrm{H}(\Delta_X^{\mathrm q}):
\mathrm{H}^{q}(\mathcal{T}_X,d_{\pi_0})
\to
\mathrm{H}^{q-1}(\mathcal{T}_X,d_{\pi_0})
\bigr),
& p=0,\\
u^p\mathrm{H}_{q-p}\bigl(
\mathrm{H}^{\bullet}(\mathcal{T}_X,d_{\pi_0}),
\mathrm{H}(\Delta_X^{\mathrm q})
\bigr),
& p\geq 1.
\end{cases}
\end{equation}
Here $\mathrm{H}_{q-p}$ denotes homology with respect to the degree $(-1,0)$ operator $\mathrm{H}(\Delta_X^{\mathrm q})$.

\begin{remark}
    The constant term $\pi_0$ of a solution of the quantum master equation
determines the $E_1$-page of the $u$-adic spectral sequence,
but $\pi_0$ does not determine $d_1$.
\end{remark}

\section{Quantum master equations for the Fermat cubic}\label{sec:examples}\label{ex:nonzero-d1}

How much of a solution to the quantum master equation is determined by the structures it induces? 
Consider the quadratic Poisson bivector $\pi_0$ associated with the Fermat cubic $C=\tfrac13(\theta_1^3+\theta_2^3+\theta_3^3)$.
We show that each lift of $\pi_0$ is determined modulo $ku$ by the first differential of its $u$-adic spectral sequence.
We also classify the corresponding filtered complexes and the induced color BV algebras on Poisson cohomology.

Let $k=\mathbb Q(\zeta)$, where $\zeta^3=1$ and $\zeta\ne1$, and let $G=(\mathbb Z/3)^2$.
Let $X$ have basis $e_1,e_2,e_3$ with $\deg e_i=(-1,g_i)$, where $g_1=(1,0)$, $g_2=(0,1)$ and $g_3=(-1,-1)$.
Take $\eps(g,h)=\zeta^{\det(g,h)}$ (cf.~\cite{Han}).
By \eqref{eq:coordinates}, $\deg x_i=(1,-g_i)$ and $\deg\theta_i=(0,g_i)$.
Thus $A$ is the quantum exterior algebra (cf.~\cite{NW})
\[
 A\cong
 \frac{k\langle x_1,x_2,x_3\rangle}
 {(x_1^2,x_2^2,x_3^2,\,
 x_1x_2+\zeta x_2x_1,\,
 x_2x_3+\zeta x_3x_2,\,
 x_3x_1+\zeta x_1x_3)}.
\]

Applying the cocycle twist of Section~\ref{sec:comparison} with $\sigma_0=\eps$, we obtain $\eps^\sigma=\eps^3=1$ and $c_i=1$.
Thus
\[
 \T_{X^!}^{\sigma}\cong
 k[y_1,y_2,y_3]\otimes\Lambda(\xi_1,\xi_2,\xi_3),
 \quad
 \Delta_{X^!}=\sum_{i=1}^3\partial_{y_i}\partial_{\xi_i}.
\]
The twist preserves products and brackets involving an element of internal degree zero.
For cyclic $(i,j,\ell)$, $F\star\xi_j\star\xi_\ell=\zeta F\xi_j\xi_\ell$ for
$F=\xi_i$ or $y_i^2$.
Henceforth, we suppress $\star$.
With this convention, \eqref{eq:fourier} gives the following
correspondence under $\mathcal F_X$,
\[
\begin{alignedat}{3}
 C&=\tfrac13\sum_i\theta_i^3 &\qquad&\longmapsto\qquad & C^!&=\tfrac13\sum_i y_i^3,\\
 v&=x_1x_2x_3 &&\longmapsto & v^!&=\zeta^{-1}\xi_1\xi_2\xi_3,\\
 \pi_0&=-\sum_{\mathrm{cyc}}x_jx_\ell\theta_i^2 &&\longmapsto &
 \pi_0^!&=-\zeta^{-1}\sum_{\mathrm{cyc}}y_i^2\xi_j\xi_\ell .
\end{alignedat}
\]
Since $3g_i=0$ and $g_1+g_2+g_3=0$, the internal degree of these six elements are zero. 
By $\partial_{y_i}C^!=y_i^2$, we obtain for every $P\in k[t]$,
\[
 \Delta_{X^!}\bigl(P(C^!)v^!\bigr)
 =\zeta^{-1}\sum_{\mathrm{cyc}}\partial_{y_i}\bigl(P(C^!)\bigr)\xi_j\xi_\ell
 =-P'(C^!)\pi_0^!.
\]

Since $\Delta_{X^!}^2=0$, substituting $t$ and $t^2/2$ for $P$ yields $\Delta_{X^!}\pi_0^!=0$ and $\Delta_{X^!}(C^!\pi_0^!)=0$, respectively.
Together with $\Delta_{X^!}C^!=0$,  $(\pi_0^!)^2=0$ and \eqref{eq:bv-bracket} yield $\{\pi_0^!,\pi_0^!\}=\{\pi_0^!,C^!\}=0$.

Since $|u|=2$ and $\T_{X^!}$ is nonnegatively graded, a solution of
bidegree $(2,0)$ with constant term $\pi_0^!$ must be of the form
$\pi_0^!+uf$, where $f$ is a polynomial of internal degree zero.
Using $\Delta_{X^!}f=\{f,f\}=0$, we obtain
\[
 u\Delta_{X^!}(\pi_0^!+uf)+\tfrac12\{\pi_0^!+uf,\pi_0^!+uf\}
 =u\{\pi_0^!,f\}.
\]
Thus \eqref{eq:quantum-master-equation} holds if and only if $f$ is a
Casimir of $\pi_0^!$. Here $\pi_0^!$ is $-\zeta^{-1}$ times the Jacobian
bivector of $C^!$ (cf.~\cite{EG}). 
Since $C^!$ is homogeneous with an isolated critical point at the origin, Pichereau's result
\cite[Proposition~4.2]{Pichereau} gives
\[
 \mathrm{HP}^0(A^!,\pi_0^!)
 =\operatorname{Cas}(A^!,\pi_0^!)
 =k[C^!].
\]
By \eqref{eq:fourier-bv}, the solutions on $X$ and $X^!$ with respective constant terms $\pi_0$ and $\pi_0^!$ are precisely
\[
 \pi_P(u)=\pi_0+uP(C),\quad
 \pi_P^!(u)=\pi_0^!+uP(C^!),\quad P(t)\in k[t].
\]
By \eqref{eq:twisted-fourier}, $\mathcal F_X$ identifies the two quantum BV complexes.

We compute the first differential $d_1^P$ of the $u$-adic spectral sequence for $\pi_P(u)$. By \eqref{eq:twisted-fourier}, it suffices to compute $d_1^P$ on $X^!$.
For $\pi_P^!(u)$ the coefficient of $u$ is $P(C^!)$. 
Thus, following Section~\ref{sec:qme} gives
\[
 D_{\pi_P^!}=d_{\pi_0^!}+u\Delta_{X^!}^{\mathrm q},
 \quad
 \Delta_{X^!}^{\mathrm q}=\Delta_{X^!}+\{P(C^!),-\}.
\]
In the following, write $\mathrm{HP}^\bullet=\mathrm{HP}^\bullet(A^!,\pi_0^!)$.
By Propositions~\ref{prop:cohomology} and~\ref{prop:quantum-spectral-sequence},
we have $E_1^{p,q}=u^p\mathrm{HP}^{q-p}$ and $d_1^P=u\mathrm H(\Delta_{X^!}^{\mathrm q})$.

Let $t=[C^!]\in\mathrm{HP}^0$ and $E=\sum_{i=1}^3 y_i\xi_i$.
Throughout this section, 
\[
 m\in \{1,\ y_1,\ y_2,\ y_3,\ 
 y_1y_2,\  y_1y_3,\ y_2y_3,\  y_1y_2y_3\}.
\]
Their residue classes form a $k$-basis of the Jacobian algebra
$k[y_1,y_2,y_3]/(y_1^2,y_2^2,y_3^2)$ of $C^!$.
For the weights $w_1=w_2=w_3=1$, we have $\deg_w C^!=w_1+w_2+w_3=3$.
The scalar factor $-\zeta^{-1}$ does not affect Poisson cohomology.
By \cite{Pichereau}, we have
\begin{equation}\label{eq:fermat-bases}
 \setlength{\arraycolsep}{5pt}
 \renewcommand{\arraystretch}{1.12}
 \begin{array}{c|cccccc}
 i & i<0 & 0 & 1 & 2 & 3 & i\geq4\\ \hline
 k[t]\text{-basis of }\mathrm{HP}^i
 & \varnothing & [1] & [E] & [\pi_0^!],\ [\{m,v^!\}]\ (m\ne1) & [mv^!] & \varnothing\\
 \operatorname{rank}_{k[t]}\mathrm{HP}^i & 0 & 1 & 1 & 8 & 8 & 0
 \end{array}
\end{equation}

Since $\Delta_{X^!}v^!=0$, we have
$\Delta_{X^!}^{\mathrm q}v^!=\Delta_{X^!}(P(C^!)v^!)
=-P'(C^!)\pi_0^!$. By \eqref{eq:cohom-fourier} and
\eqref{eq:quantum-spectral-e1},
\begin{equation}\label{eq:fermat-d1}
 d_1^P[v]=-u[P'(C)\pi_0],\qquad
 d_1^P[v^!]=-uP'(t)[\pi_0^!].
\end{equation}
Since $[\pi_0^!]$ belongs to the $k[t]$-basis of $\mathrm{HP}^2$
in \eqref{eq:fermat-bases}, we obtain
\[
 d_1^P[v]=d_1^Q[v]
 \iff P'=Q'
 \iff P-Q\in k.
\]
Thus $d_1^P[v]$ determines $P$ modulo constants.

To classify the filtered complexes and the induced BV algebras, we compute the action of $\mathrm H(\Delta_{X^!}^{\mathrm q})$ on $\mathrm{HP}^\bullet$.
Since $t=[C^!]$, we have $h(t)[F]=[h(C^!)F]$ for every $h\in k[t]$ and every Poisson cocycle $F$.
By \eqref{eq:bv-bracket} and \eqref{eq:leibniz},
\[
 \Delta_{X^!}^{\mathrm q}\bigl(h(C^!)F\bigr)
 =h(C^!)\Delta_{X^!}F+(h'+P'h)(C^!)\{C^!,F\}.
\]

Substituting $E$ and $mv^!$ for $F$ and passing to cohomology,
we obtain the action of $\mathrm H(\Delta_{X^!}^{\mathrm q})$
in odd degrees:
\begin{equation}\label{eq:fermat-bv}
\begin{aligned}
 h[E]&\longmapsto 3\bigl(h+t(h'+P'h)\bigr),\\
 h[v^!]&\longmapsto -(h'+P'h)[\pi_0^!],\\
 h[mv^!]&\longmapsto
 \left(h+\frac{3t}{\deg m}(h'+P'h)\right)
 [\{m,v^!\}]\qquad(m\ne1).
\end{aligned}
\end{equation}
The last one uses the relation $[m\pi_0^!]=-\frac{3t}{\deg m}[\{m,v^!\}]$ in $\mathrm{HP}^2$ for $m\ne1$ (cf.~\cite{Pichereau}).

The even classes $h[1]$, $h[\pi_0^!]$ and $h[\{m,v^!\}]$ for $m\ne1$ admit the respective $D_{\pi_P^!}$-closed lifts
$ h(C^!)$, $h(C^!)\pi_0^!$ and 
$ h(C^!)\{m,v^!\}-u(h'+P'h)(C^!)m$, respectively.
Taking the coefficient of $u$ in each cocycle equation shows that $\mathrm H(\Delta_{X^!}^{\mathrm q})$ vanishes in even degrees.

We compute the kernel and cokernel of $\mathrm H(\Delta_{X^!}^{\mathrm q})\colon \mathrm{HP}^{\mathrm{odd}}\to\mathrm{HP}^{\mathrm{even}}$.
Suppose $\deg P=n>0$. The three operators on $k[t]$ in \eqref{eq:fermat-bv} raise polynomial degrees by $n,n-1,n$, respectively.
Hence $\mathrm H(\Delta_{X^!}^{\mathrm q})$ is injective on $\mathrm{HP}^{\mathrm{odd}}$.
It gives the graded decomposition
\[
 \mathrm{HP}^{\mathrm{even}}
 =\operatorname{im}\mathrm H(\Delta_{X^!}^{\mathrm q})\oplus W_n,\quad
 W_n
 =k[t]_{<n}[1]\oplus k[t]_{<n-1}[\pi_0^!]
 \oplus\bigoplus_{m\ne1}k[t]_{<n}[\{m,v^!\}],
\]
where $k[t]_{<s}=\bigoplus_{0\le j<s}kt^j$.
In particular, $\dim_k W_n^0=n$ and $\dim_k W_n^2=8n-1$.

If $P$ is constant, the first and third operators in
\eqref{eq:fermat-bv} are diagonal with nonzero entries in the
monomial basis, while the second is $-d/dt$. Thus the restriction
of $\mathrm H(\Delta_{X^!}^{\mathrm q})$ to
$\mathrm{HP}^{\mathrm{odd}}$ is surjective with kernel
$k\cdot[v^!]$ (cf.~\cite{EG}).

By \eqref{eq:quantum-spectral-e2}, for each $p\geq1$ we have
\begin{equation}\label{eq:fermat-e2}
 \renewcommand{\arraystretch}{1.2}
 \begin{array}{c|cccc}
  & \dim_k E_2^{p,p} & \dim_k E_2^{p,p+1} & \dim_k E_2^{p,p+2} & \dim_k E_2^{p,p+3}\\ \hline
  P\in k       & 0 & 0 & 0 & 1\\
  \deg P=n>0   & n & 0 & 8n-1 & 0
 \end{array}
\end{equation}
For $p=0$, there are no incoming differentials, so
$E_2^{0,0}=\mathrm{HP}^0$, $E_2^{0,1}=0$ and $E_2^{0,2}=\mathrm{HP}^2$.
Moreover, $E_2^{0,3}=k\cdot[v^!]$ if $P$ is constant and $E_2^{0,3}=0$ otherwise.
In every column, $E_2^{p,q}=0$ for $q-p<0$ or $q-p>3$.

For degree reasons, the only possible nonzero higher differential is
$ d_2\colon E_2^{p,p+3}\longrightarrow E_2^{p+2,p+2}$.
If $P$ is nonconstant, $E_2^{p,p+3}$ vanishes, and $E_2^{p+2,p+2}$ vanishes if $P$ is constant.
Hence the spectral sequence degenerates at $E_2$.

For nonconstant $P$, the dimensions in \eqref{eq:fermat-e2} depend
only on $\deg P$. Does the same hold for the filtered isomorphism
class of the quantum BV complex?

By \eqref{eq:quantum-spectral-e1}, a $k[[u]]$-linear filtered chain isomorphism induces a linear isomorphism on Poisson cohomology intertwining the BV operators, but does not necessarily preserve the product. 
Therefore we also consider when two lifts of $\pi_0$ induce isomorphic color BV algebras on Poisson cohomology.

\begin{proposition}\label{prop:fermat-classification}
Let $\pi_0$ be the quadratic Poisson bivector associated with the
Fermat cubic $C$. For $P,Q\in k[t]$, consider the two lifts
 $\pi_P(u)=\pi_0+uP(C)$ and $ \pi_Q(u)=\pi_0+uQ(C)$.
\begin{enumerate}
\item[\textup{(i)}]
The quantum BV complexes $ (\T_X[[u]],D_{\pi_P})$ and $ (\T_X[[u]],D_{\pi_Q})$, equipped with the $u$-adic filtration, are isomorphic as $\widehat G$-graded filtered complexes over $k[[u]]$ if and only if either $P,Q\in k$ or $\deg_t P=\deg_t Q>0$.

\item[\textup{(ii)}]
The induced $\widehat G$-graded color BV algebra structures on
$\mathrm{HP}^\bullet(A,\pi_0)$ are isomorphic to each other if and only if
\[
 Q(t)=P(at)+b
 \qquad\text{for some }a\in k^\times,\ b\in k.
\]
\end{enumerate}
\end{proposition}

\begin{proof}
By \eqref{eq:twisted-fourier} and \eqref{eq:cohom-fourier}, it suffices to
work on $X^!$.

\textup{(i)}Since the filtered chain isomorphisms preserve $\dim_k E_2^{1,1}$, this proves necessity.

To prove sufficiency, we consider the following two cases.
If $P,Q\in k$, the two differentials coincide, so the identity map gives the filtered chain isomorphism.
It remains to consider the case of $\deg_t P=\deg_t Q=n>0$.
Choose a homogeneous basis $(\ell_i)$ of a complement to $\ker d_{\pi_0^!}$ and
homogeneous cocycles $a_j$ to represent a basis of $\mathrm{HP}^{\mathrm{odd}}$ over $k$.
Lift a homogeneous basis of $W_n$ to $D_{\pi_P^!}$-cocycles $w_\alpha^P$.
Since $d_{\pi_0^!}\ell_i$ form a basis of $\operatorname{im}d_{\pi_0^!}$ and $\mathrm H(\Delta_{X^!}^{\mathrm q})$ identifies $\mathrm{HP}^{\mathrm{odd}}$ with a complement of $W_n$ in $\mathrm{HP}^{\mathrm{even}}$, 
these vectors 
\begin{align}\label{eq:proof-basis}
  \ell_i,\quad D_P\ell_i,\quad a_j,\quad \Delta_{X^!}^{\mathrm q}a_j,\quad w_\alpha^P 
\end{align}
after modulo $u$ form a basis of $\T_{X^!}$.
As $|u|=2$ and $V=\bigoplus_{i=0}^3 V^i$, the transition matrix from the reduced vectors to their lifts is block unitriangular.
Hence \eqref{eq:proof-basis} form a $k[u]$-basis of $V[u]$.
In this basis, since $D_P^2=0$ and $V[u]$ is torsion free over $k[u]$, the only nonzero maps are
\[
  \ell_i\longmapsto D_P\ell_i,\qquad a_j\longmapsto u\Delta_{X^!}^{\mathrm q}a_j,
\]

Using the same $\ell_i$, $a_j$ and basis of $W_n$ for $Q$,
we obtain a graded chain isomorphism by matching the basis elements, which extends to the $u$-adic completions.

\textup{(ii)} Let
\[
 T\colon
 \bigl(\mathrm{HP}^\bullet,
 \mathrm H(\Delta_{X^!}+\{P(C^!),-\})\bigr)
 \xrightarrow{\sim}
 \bigl(\mathrm{HP}^\bullet,
 \mathrm H(\Delta_{X^!}+\{Q(C^!),-\})\bigr)
\]
be an isomorphism of graded color BV algebras.
By \eqref{eq:fermat-bases}, $T(t)=at+c$ and $T([E])=s[E]$ for some $a,s\in
k^\times$ and $c\in k$.
By the proof of Proposition~\ref{prop:cohomology}, both BV operators generate the same Schouten bracket on $\mathrm{HP}^\bullet$.
Hence $T$ preserves this bracket.
Applying $T$ to $\{[E],t\}=-3t$ gives $-3sat=-3(at+c)$, then $s=1$ and $c=0$.
Since $T$ fixes $[E]$, \eqref{eq:fermat-bv} gives
$1+atP'(at)=1+tQ'(t).$
Hence $Q'(t)=aP'(at)$ and $Q(t)-P(at)\in k$.

Conversely, suppose that $Q(t)=P(at)+b$, for $a\in k^\times$ and $b\in k$.
Define a $k$-linear map $T\colon\mathrm{HP}^\bullet\to\mathrm{HP}^\bullet$ by
\[
 T(h(t)x)=
 \begin{cases}
  a h(at)x, & x=[\pi_0^!],\\
  h(at)x,   & x\ne[\pi_0^!],
 \end{cases}
\]
where $h\in k[t]$ and $x$ ranges over the $k[t]$-basis elements in \eqref{eq:fermat-bases}.
Since $a\in k^\times$, $T$ is a bidegree-preserving bijection.
By replacing $a$ by $a^{-1}$, it gives the inverse of $T$.

Since $[E]^2=0$ and $\mathrm{HP}^i=0$ for $i>3$, it suffices to check that $T$ preserves the twisted products of $[E]$ with the basis elements of $\mathrm{HP}^2$ in \eqref{eq:fermat-bases}.
For any homogeneous polynomial $f$, Euler's identity gives
$E\{f,v^!\}=(\deg f)fv^!$. Since $\{C^!,v^!\}=-\pi_0^!$, we obtain
\[
  [E][\pi_0^!]=-3t[v^!],\quad
  [E][\{m,v^!\}]=(\deg m)[mv^!]\quad \text{for } m\ne1.
\]
Since $T$ preserves these twisted products and internal degrees, it also preserves the original color product.

Finally, by \eqref{eq:fermat-bv} and the chain rule $ \frac{d}{dt}h(at)+Q'(t)h(at)=a(h'+P'h)(at)$, $T$ intertwines the BV operators in odd degrees.
And both vanish in even degrees.
\end{proof}

\begin{corollary}\label{cor:fermat-distinction}
For $\lambda\in k^\times$, let
$ \pi_\lambda(u)=\pi_0+u(C+\lambda C^2)$.
The associated quantum BV complexes are pairwise isomorphic as
$\widehat G$-graded filtered complexes over $k[[u]]$.
The induced $\widehat G$-graded color BV algebras on
$\mathrm{HP}^\bullet(A,\pi_0)$ are pairwise nonisomorphic over $k$.
\end{corollary}

\begin{proof}
The first assertion follows from
Proposition~\ref{prop:fermat-classification}\textup{(i)}.
By Proposition~\ref{prop:fermat-classification}~\textup{(ii)}, an isomorphism of the induced BV algebras
implies
\[
 t+\mu t^2=at+\lambda a^2t^2+b
\]
for some $a\in k^\times$ and $b\in k$.
Comparing coefficients gives $b=0$, $a=1$ and $\mu=\lambda$.
\end{proof}

\begin{ack}
    This work is supported by NSFC (No. 12271377, 12690015 and W2612040).
\end{ack}

\end{document}